\documentclass[12pt]{amsart}
\usepackage[utf8]{inputenc}
\usepackage{amsmath,amssymb,amsthm}
\usepackage{enumerate, euler, palatino}
\usepackage[colorlinks=true]{hyperref}
\hypersetup{urlcolor=blue, citecolor=red , linkcolor= blue}
\usepackage{cite}
\usepackage[a4paper,margin=2.5cm]{geometry}

\theoremstyle{plain}
\newtheorem{theorem}{Theorem}[section]
\newtheorem{proposition}[theorem]{Proposition}
\newtheorem{lemma}[theorem]{Lemma}
\newtheorem{corollary}[theorem]{Corollary}

\theoremstyle{definition}

\newtheorem{example}[theorem]{Example}
\newtheorem{remark}[theorem]{Remark}

\begin{document}

\title[A normality transfer principle]{A normality transfer principle for the holomorphic functional calculus in unital \(C^*\)-algebras}

\author{Hranislav Stanković}
\address{Faculty of Electronic Engineering, University of Niš, Aleksandra Medvedeva 4, 18000 Niš, Serbia}
\email{hranislav.stankovic@elfak.ni.ac.rs}

\subjclass[2020]{Primary 47B15, 47A12; Secondary 47A60, 46L05}
\keywords{normality; numerical range; holomorphic functional calculus; normal powers; essential normality}

\begin{abstract}
Let $K$ be a nonempty closed convex subset of a plane domain $\Omega$,
and let $(f_j)_{j\in\Lambda}$ be a family of holomorphic functions on
$\Omega$ with at least one nonconstant member. We characterize the
holomorphic functions $g$ for which normality of all $f_j(a)$ forces
normality of $g(a)$ for every element $a$ of a unital $C^*$-algebra
with numerical range in $K$. The criterion involves common level sets
and orders of vanishing in the interior of $K$ and allows restrictions
on the joint spectrum. For a single nonconstant $f$, normality of $f(a)$
forces normality of $a$ for every such $a$ if and only if
$f$ is injective on the interior of $K$. We determine the least order
of a matrix counterexample whenever transfer fails. An at most countable
subfamily always suffices, whereas a finite one need not. Applications
include an extension of Kurepa's closed-sector theorem, sharp sector
bounds for arbitrary powers and criteria for essential normality.
\end{abstract}

\maketitle

\bigskip

\section{Introduction}

\bigskip

Let $\mathcal{H}$ be a nonzero complex Hilbert space. We write $\mathcal{B}(\mathcal{H})$ for the algebra of bounded linear operators on $\mathcal{H}$ and $\mathcal{W}(T)$ for the numerical range of $T\in\mathcal{B}(\mathcal{H})$. Determining when a root of a normal operator is normal is a classical problem. Putnam \cite{Put} proved that a square root $T$ of a normal operator is normal whenever $0\notin\operatorname{int}\overline{\mathcal{W}(T)}$. Kurepa \cite[Theorems~4 and~5]{Kur} subsequently obtained two higher-power analogues: an open sector of opening $2\pi/n$ suffices when $T^n$ is invertible and normal, and the corresponding closed sector suffices when $T^n$ is compact and normal. Kurepa also studied similarity of roots and logarithms of normal operators to normal operators, and analytic functions of operators under compactness assumptions. Related structural results may be found in \cite{DK,Ker,Kit,RR,St2}. Gilfeather \cite{Gil0,Gil} developed a functional calculus for decomposable operators and used reduction theory to describe the structure of the solutions $T$ of $f(T)=N$, where $f$ is analytic and $N$ is normal.

In another direction, Stampfli \cite{St1} proved that a hyponormal operator with a normal power is normal, and Ando \cite{Ando} extended this result to paranormal operators. Ando's theorem was further extended to $k$-paranormal, absolute-$k$-paranormal and absolute-$(p,r)$-paranormal operators \cite{SK1,SK2}, and to completely normaloid operators, that is, operators whose restrictions to reducing subspaces are all normaloid \cite{DKS}. For $k$-quasi-paranormal operators, a normal power forces an orthogonal decomposition into a normal and a nilpotent summand \cite{KS,SK1}.

These results suggest a general question: given an arbitrary family $(f_j)_{j\in\Lambda}$ of holomorphic functions and a holomorphic function $g$, under what geometric restrictions on the numerical range does normality of all $f_j(a)$ force normality of $g(a)$? We answer this question for arbitrary closed convex sets and elements of unital $C^*$-algebras. The characterization has two components. First, $g(z)=g(w)$ whenever $z$ and $w$ are interior points with $f_j(z)=f_j(w)$ for all $j\in\Lambda$. Second, at each interior point $z$, the order of vanishing of $g-g(z)$ is at least that of $f_j-f_j(z)$ for some $j\in\Lambda$, with infinite order assigned to the identically zero function. The boundary of the convex set requires neither condition. The reason is the classical reducing-eigenvalue property for the boundary of the numerical range \cite{Hil}. Our proof combines this property with the holomorphic functional calculus in irreducible representations. In contrast to the structural approach to analytic operator roots, the criterion is universal, applies to several holomorphic functions simultaneously, and characterizes transfer to an arbitrary holomorphic function $g$. In addition, the criterion can be localized to a specified set of joint spectral values, and we determine the least dimension of a matrix counterexample whenever the implication fails. The index set $\Lambda$ is arbitrary, and no topology or measure on it is required. We also show that at most countably many functions always suffice to preserve the generated $C^*$-algebra and the two scalar conditions, whereas finite subfamilies need not suffice for unrestricted transfer.

Taking $g(z)=z$ yields an injectivity criterion for normality, and in the one-function case this amounts precisely to injectivity on the interior of the prescribed convex set. For $f(z)=z^n$, it extends Kurepa's closed-sector criterion to arbitrary bounded normal powers, without invertibility or compactness. The sector opening is sharp for $n\ge3$. Taking $f(z)=e^z$ gives a strip criterion related to the literature on normal operator exponentials and logarithms \cite{Chi,Kur,Kur2}. We present these as applications of the general characterization rather than as isolated normal-root criteria.

Normality of coprime powers and criteria involving an accretive odd power have previously been investigated in \cite{DM,Kit,StaA,StaB}. Dehimi and Mortad \cite[Theorem~3.25]{DM} proved that a boundedly invertible operator (not necessarily bounded) with two coprime normal powers is normal. The bounded case with kernel stabilization is covered by \cite[Theorem~3.3]{StaB}, and the square/odd-power case is closely related to \cite[Theorem~3.1]{StaB} and \cite{StaA}. Kittaneh \cite[Theorem~1(b)]{Kit} obtained a normal-plus-square-zero decomposition under polynomial normality assumptions involving a normal square and a polynomial with exactly one odd-degree term. The decomposition for arbitrary exponents in the present paper can also be deduced from the coprime-power criterion in \cite[Theorem~3.3]{StaB} by passing to the injective summand. We include a direct proof and identify the normal power of that summand, extended by zero, through the continuous functional calculus of the given normal powers.

The paper is organized as follows. Section~\ref{sec:prelim} collects notation and preliminary facts. Section~\ref{sec:transfer} contains the characterization, its consequences for a single function, and a countable reduction for arbitrary families. In Section~\ref{sec:powers}, we determine which powers $a^k$ are necessarily normal when prescribed powers of $a$ are normal. We also characterize the entire functions $g$ for which the same hypotheses imply normality of $g(a)$. The section concludes with a canonical decomposition for operators with two normal powers. Section~\ref{sec:arbitrary} characterizes the closed convex sets $K$ for which normality of $T^p$ and $\mathcal{W}(T^q)\subseteq K$ imply normality of $T^q$. Finally, Section~\ref{sec:essential} applies the criterion in the Calkin algebra and gives the corresponding sharp essential-normality statements.

\bigskip

\section{Preliminaries}\label{sec:prelim}

\bigskip

For a subset $E$ of $\mathbb{C}$, we denote its interior, closure, boundary and convex hull by $\operatorname{int}E$, $\overline{E}$, $\partial E$ and $\operatorname{conv}E$, respectively. All interiors and boundaries are taken in $\mathbb{C}$. A domain is a nonempty connected open subset of $\mathbb{C}$. Throughout the paper, $\mathbb{N}=\{1,2,\ldots\}$ and $\mathbb{N}_0=\mathbb{N}\cup\{0\}$.

For a unital $C^*$-algebra $\mathcal{A}$, we denote its unit by $\mathbf{1}$, its centre by $Z(\mathcal{A})=\{b\in\mathcal{A}:bc=cb\text{ for all }c\in\mathcal{A}\}$ and the spectrum of $a\in\mathcal{A}$ by $\sigma_{\mathcal{A}}(a)$ (or simply $\sigma(a)$). An element $a$ is normal if $a^*a=aa^*$. For a family $(a_j)_{j\in\Lambda}$ in $\mathcal{A}$, we write $C^*(\mathbf{1},a_j:j\in\Lambda)$ for the unital $C^*$-subalgebra generated by its members. When $\Lambda=\{1,\ldots,r\}$, we also write $C^*(\mathbf{1},a_1,\ldots,a_r)$. We denote by $M_n(\mathbb{C})$ the algebra of complex $n\times n$ matrices. For operators, $I$ denotes the identity operator.

The state numerical range of $a\in\mathcal{A}$ is defined by
\[
 V_{\mathcal{A}}(a)=\{\varphi(a):\varphi\text{ is a state on }\mathcal{A}\}.
\]
Here a state is a positive linear functional $\varphi$ on $\mathcal{A}$ with $\varphi(\mathbf{1})=1$. The set $V_{\mathcal{A}}(a)$ is a compact convex subset of $\mathbb{C}$ containing $\sigma_{\mathcal{A}}(a)$. When the ambient algebra is clear from the context, we write simply $V(a)$. For $A\in\mathcal{B}(\mathcal{H})$, let
\[
 \mathcal{W}(A)=\{\langle Ax,x\rangle:x\in\mathcal{H},\ \|x\|=1\},
\]
where the inner product is linear in the first variable. By Stampfli and Williams \cite[Theorem~6]{SW}
and the convexity of $\mathcal{W}(A)$, we have
\[
 V_{\mathcal{B}(\mathcal{H})}(A)
 =\overline{\operatorname{conv}\mathcal{W}(A)}
 =\overline{\mathcal{W}(A)}.
\]

If $\mathcal{D}$ is a unital $C^*$-subalgebra of
$\mathcal{A}$ containing $\mathbf{1}$, then
\[
 V_{\mathcal{D}}(d)=V_{\mathcal{A}}(d)
 \qquad(d\in\mathcal{D}),
\]
by the state extension theorem. Moreover, if
$\pi:\mathcal{A}\to\mathcal{B}$ is a unital
$*$-homomorphism between unital $C^*$-algebras, then
\[
 V_{\mathcal{B}}(\pi(a))\subseteq V_{\mathcal{A}}(a)
 \qquad(a\in\mathcal{A}),
\]
since $\varphi\circ\pi$ is a state on $\mathcal{A}$
whenever $\varphi$ is a state on $\mathcal{B}$.
If $\pi$ is injective, the inclusion becomes an
equality, since $\mathcal{A}$ is then
$*$-isomorphic to the unital $C^*$-subalgebra
$\pi(\mathcal{A})$ of $\mathcal{B}$ (see \cite{GR,Mur}).

By spectral permanence, if $\mathcal{D}$ is a unital $C^*$-subalgebra of $\mathcal{A}$ containing $\mathbf{1}$, then
\[
 \sigma_{\mathcal{D}}(d)=\sigma_{\mathcal{A}}(d)
 \qquad(d\in\mathcal{D}).
\]
Thus, for $\lambda$ outside this spectrum, the resolvent
$(\lambda\mathbf{1}-d)^{-1}$ is the same in both algebras.
Integrating the resolvent against a function $f$ holomorphic on a
neighbourhood of the spectrum gives the same element $f(d)$ in both
algebras. In particular, $f(d)\in\mathcal{D}$ and $df(d)=f(d)d$.

If $\pi$ is a unital $*$-homomorphism from $\mathcal{A}$ to
$\mathcal{B}$, then for every $\lambda\notin\sigma_{\mathcal{A}}(a)$,
\[
 \pi\bigl((\lambda\mathbf{1}-a)^{-1}\bigr)
 =(\lambda\mathbf{1}-\pi(a))^{-1}.
\]
Thus $\sigma_{\mathcal{B}}(\pi(a))\subseteq\sigma_{\mathcal{A}}(a)$.
Applying $\pi$ to the resolvent integral gives
$\pi(f(a))=f(\pi(a))$ for every $f$ holomorphic on a
neighbourhood of $\sigma_{\mathcal{A}}(a)$ (see \cite{Mur}).

A representation of a $C^*$-algebra $\mathcal{A}$ on a Hilbert space $\mathcal{H}$ is a $*$-homomorphism $\pi:\mathcal{A}\to\mathcal{B}(\mathcal{H})$. It is called faithful if it is injective, and irreducible if it is nonzero and the only closed subspaces invariant under every operator in $\pi(\mathcal{A})$ are $\{0\}$ and $\mathcal{H}$. Every unital $C^*$-algebra admits a faithful unital representation. Every irreducible representation of a unital $C^*$-algebra is unital. By Schur's lemma, a nonzero representation $\pi$ is irreducible if and only if
\[
 \pi(\mathcal{A})'=\mathbb{C}I,
\]
where $\pi(\mathcal{A})'$ denotes the commutant of $\pi(\mathcal{A})$ in $\mathcal{B}(\mathcal{H})$. The existence of irreducible representations of a nonzero unital $C^*$-algebra follows from the existence of pure states and the GNS construction. Moreover, irreducible representations separate points, that is,
\[
 \bigcap_{\pi\ \mathrm{irreducible}}\ker\pi=\{0\}.
\]
Together with Schur's lemma, this yields the characterization
\[
 b\in Z(\mathcal{A})\quad\Longleftrightarrow\quad
 \pi(b)\in\mathbb{C}I
 \quad\text{for every irreducible representation }\pi.
\]
We refer to \cite{Mur} for these standard facts.

Let $\Lambda$ be a nonempty index set, and let $\mathbb{C}^{\Lambda}$ denote the set of complex families indexed by $\Lambda$. For a commuting family $(b_j)_{j\in\Lambda}$ of normal elements of a unital $C^*$-algebra, the $C^*$-algebra $\mathcal{D}=C^*(\mathbf{1},b_j:j\in\Lambda)$ is commutative by Fuglede's theorem \cite{Fug}. We use the joint spectrum
\[
 \sigma((b_j)_{j\in\Lambda})=
 \{(\chi(b_j))_{j\in\Lambda}:\chi\in\Delta(\mathcal{D})\},
\]
where $\Delta(\mathcal{D})$ denotes the character space of a unital commutative $C^*$-algebra $\mathcal{D}$, that is, the set of nonzero multiplicative linear functionals on $\mathcal{D}$. For a singleton family, this definition agrees with the usual spectrum (under the natural identification with $\mathbb{C}$), by the characterization of the spectrum in a unital commutative Banach algebra in terms of characters and by spectral permanence. For a finite family, we also use the notation $\sigma(b_1,\ldots,b_r)$.

For a holomorphic function $u$ on a domain $\Omega$ and $z\in\Omega$, let
\[
 \nu_u(z)=\min\{k\in\mathbb{N}:\ u^{(k)}(z)\neq0\},
\]
with $\min\varnothing=\infty$. Since $\Omega$ is connected, $\nu_u(z)=\infty$ occurs exactly when $u$ is constant. For nonconstant $u$, the integer $\nu_u(z)$ is the order of the zero of $u-u(z)$ at $z$. More explicitly, there is a holomorphic function $h$ on $\Omega$ such that
\[
 u(w)-u(z)=(w-z)^{\nu_u(z)}h(w),\qquad h(z)\ne0.
\]
Indeed, the Taylor expansion at $z$ shows that the quotient
$(u(w)-u(z))/(w-z)^{\nu_u(z)}$ has a removable singularity at $z$
and that its value there is $u^{(\nu_u(z))}(z)/\nu_u(z)!$.
In particular, $\nu_u(z)=1$ if and only if $u'(z)\ne0$. For example, if $u(w)=w^n$ with $n\ge1$, then $\nu_u(0)=n$ and $\nu_u(z)=1$ for $z\ne0$.

Let $F=(f_j)_{j\in\Lambda}$ be a family of holomorphic functions on $\Omega$ with at least one nonconstant member. Put
\[
 m_F(z)=\min_{j\in\Lambda}\nu_{f_j}(z).
\]
Since at least one member is nonconstant and the finite values of $\nu_{f_j}(z)$ are positive integers, this minimum is finite and attained at every $z\in\Omega$, even when $\Lambda$ is infinite. We regard $F$ as the map $F:\Omega\to\mathbb{C}^{\Lambda}$ given by $F(z)=(f_j(z))_{j\in\Lambda}$. For $\xi\in\mathbb{C}^{\Lambda}$, its fibre over $\xi$ is the set $F^{-1}(\xi)=\{z\in\Omega:F(z)=\xi\}$, and we write $F'(z)=(f_j'(z))_{j\in\Lambda}$. In particular, $F'(z)\ne0$ means that $f_j'(z)\ne0$ for at least one $j\in\Lambda$.

A closed subspace $\mathcal{M}$ of $\mathcal{H}$ is said to reduce $T\in\mathcal{B}(\mathcal{H})$ if it is invariant under both $T$ and $T^*$. In this case we write $T=T_0\oplus T_1$, where $T_0$ and $T_1$ are the restrictions of $T$ to $\mathcal{M}$ and $\mathcal{M}^\perp$, respectively.

The following lemma explains the role of the boundary of the prescribed convex set in our normality transfer criterion. In particular, it shows that boundary eigenvalues cannot give rise to nontrivial nilpotent parts in the corresponding primary components.

\begin{lemma}\label{lem:boundary}
Let $K\subseteq\mathbb{C}$ be a nonempty closed convex set, and let $A\in\mathcal{B}(\mathcal{H})$ satisfy $\mathcal{W}(A)\subseteq K$. If $\lambda\in\partial K$ is an eigenvalue of $A$, then $\ker(A-\lambda I)$ reduces $A$. Furthermore,
\[
 \ker\bigl((A-\lambda I)^j\bigr)=\ker(A-\lambda I)\qquad(j\ge1).
\]
\end{lemma}
\begin{proof}
Since $\lambda$ is an eigenvalue of $A$, it belongs to $\mathcal{W}(A)$. As $\overline{\mathcal{W}(A)}\subseteq K$ and $\lambda\in\partial K$, no open disc centred at $\lambda$ is contained in $\overline{\mathcal{W}(A)}$. Hence $\lambda$ is an eigenvalue of $A$ lying on the boundary of $\overline{\mathcal{W}(A)}$, and Hildebrandt's theorem \cite{Hil} gives $\ker(A-\lambda I)\subseteq\ker(A^*-\overline{\lambda}I)$. Thus $M=\ker(A-\lambda I)$ is invariant under $A$ and $A^*$, so it reduces $A$. The restriction of $A-\lambda I$ to $M^\perp$ is injective, as are all its powers, which gives the second assertion.
\end{proof}

\bigskip

\section{A characterization of normality transfer}\label{sec:transfer}

\bigskip

The following theorem is the main result. The set $L$ allows us to restrict the characterization to prescribed joint spectral values. Taking $L=\mathbb{C}^{\Lambda}$ gives the unrestricted normality transfer criterion.

\begin{theorem}\label{thm:transfer}
Let $\Omega\subseteq\mathbb{C}$ be a domain, let $K\subseteq\Omega$ be a nonempty closed convex subset of $\mathbb{C}$, and let $F=(f_j)_{j\in\Lambda}$ be a family of holomorphic functions on $\Omega$ with at least one nonconstant member, indexed by an arbitrary nonempty set $\Lambda$. Let $g$ be holomorphic on $\Omega$ and let $L\subseteq\mathbb{C}^{\Lambda}$. The following are equivalent.
\begin{enumerate}[\rm($i$)]
 \item Both of the following conditions hold:
 \begin{align}
 &z,w\in\operatorname{int} K,\quad F(z)=F(w)\in L
       \ \Longrightarrow\ g(z)=g(w), \label{eq:collision}\\
 &z\in\operatorname{int} K,\quad F(z)\in L
       \ \Longrightarrow\ \nu_g(z)\ge m_F(z). \label{eq:order}
 \end{align}
 \item For every unital $C^*$-algebra $\mathcal{A}$ and $a\in\mathcal{A}$ with $V_{\mathcal{A}}(a)\subseteq K$, if $f_j(a)$ is normal for every $j\in\Lambda$ and
 \[
 \sigma((f_j(a))_{j\in\Lambda})\subseteq L,
 \]
 then $g(a)$ is normal.
 \item The implication in ($ii$) holds for all complex square matrices of every finite order.
\end{enumerate}
Moreover, for a fixed integer $n\ge2$, the implication in ($ii$) holds for $\mathcal{A}=M_n(\mathbb{C})$ if and only if \eqref{eq:collision} holds and
\begin{equation}\label{eq:finiteorder}
 \nu_g(z)\ge\min\{m_F(z),n\}
 \quad(z\in\operatorname{int} K,\ F(z)\in L).
\end{equation}
\end{theorem}

\begin{proof}
($i$)$\Rightarrow$($ii$). Put $\mathcal{C}=C^*(\mathbf{1},a)$ and $b_j=f_j(a)$ for $j\in\Lambda$. By spectral permanence, $\sigma_{\mathcal{C}}(a)=\sigma_{\mathcal{A}}(a)\subseteq K\subseteq\Omega$. Hence, by the properties of the holomorphic functional calculus, we have $b_j\in\mathcal{C}$ and $ab_j=b_ja$ for every $j\in\Lambda$. By Fuglede's theorem \cite{Fug}, applied in a faithful representation, $ab_j^*=b_j^*a$. Hence $b_j$ commutes with $a^*$ as well and belongs to $Z(\mathcal{C})$. Consequently, the unital $C^*$-algebra $\mathcal{D}=C^*(\mathbf{1},b_j:j\in\Lambda)$ is contained in $Z(\mathcal{C})$ and is therefore commutative.

Let $\pi:\mathcal{C}\to\mathcal{B}(\mathcal{H})$ be a nonzero irreducible representation and put $A=\pi(a)$. Since $\mathcal{D}\subseteq Z(\mathcal{C})$, Schur's lemma gives $\pi(\mathcal{D})\subseteq\mathbb{C}I$. Thus, for each $d\in\mathcal{D}$, there is a unique scalar $\chi(d)$ such that $\pi(d)=\chi(d)I$. Since $\pi$ is a unital $*$-homomorphism, the map $\chi:\mathcal{D}\to\mathbb{C}$ is a nonzero multiplicative linear functional, hence a character. Setting $\xi_j=\chi(b_j)$, we have $\pi(b_j)=\xi_j I$ for every $j\in\Lambda$ and, by the definition of the joint spectrum and the spectral hypothesis in ($ii$),
\[
 \xi=(\xi_j)_{j\in\Lambda}=(\chi(b_j))_{j\in\Lambda}
 \in\sigma((b_j)_{j\in\Lambda})\subseteq L.
\]
Since $\pi$ is unital, the compatibility of the holomorphic functional calculus with unital $*$-homomorphisms gives
\[
 f_j(A)=f_j(\pi(a))=\pi(f_j(a))=\pi(b_j)=\xi_j I
 \qquad(j\in\Lambda).
\]
Moreover, by the numerical range inclusion under unital $*$-homomorphisms and the state extension theorem,
\[
 \mathcal{W}(A)\subseteq V_{\mathcal{B}(\mathcal{H})}(A)
 \subseteq V_{\mathcal{C}}(a)=V_{\mathcal{A}}(a)\subseteq K.
\]
Consequently,
\begin{equation}\label{eq:fibre}
 f_j(A)=\xi_j I\quad(j\in\Lambda),\qquad \mathcal{W}(A)\subseteq K.
\end{equation}

Choose $\ell\in\Lambda$ such that $f_\ell$ is
nonconstant. By the spectral mapping theorem,
\[
 f_\ell(\sigma(A))
 =\sigma(f_\ell(A))
 =\{\xi_\ell\},
\]
and hence $\sigma(A)\subseteq f_\ell^{-1}(\xi_\ell)$.
Since $f_\ell-\xi_\ell$ is a nonzero holomorphic
function on the domain $\Omega$, its zeros have
no accumulation point in $\Omega$. The compactness
of $\sigma(A)\subseteq\Omega$ therefore implies that
\[
 \sigma(A)=\{\lambda_1,\ldots,\lambda_s\}
\]
for some distinct points $\lambda_1,\ldots,\lambda_s$.

For each $i$ put $r_i=\nu_{f_\ell}(\lambda_i)$.
By successively factoring out the zeros of
$f_\ell-\xi_\ell$ at the distinct points
$\lambda_1,\ldots,\lambda_s$, we obtain
\[
 f_\ell(z)-\xi_\ell
 =h(z)\prod_{i=1}^s(z-\lambda_i)^{r_i},
\]
where $h$ is holomorphic on $\Omega$ and
$h(\lambda_i)\ne0$ for every $i=1,\ldots,s$. 
The holomorphic functional calculus gives
\[
 0=f_\ell(A)-\xi_\ell I
 =h(A)\prod_{i=1}^s(A-\lambda_i I)^{r_i}.
\]
Since
\[
 0\notin h(\sigma(A))=\sigma(h(A)),
\]
the operator $h(A)$ is invertible. Consequently,
\[
 \prod_{i=1}^s(A-\lambda_i I)^{r_i}=0.
\]
Thus $A$ is an algebraic operator.

Since the polynomials $(z-\lambda_i)^{r_i}$ are
pairwise relatively prime, the primary decomposition
of $A$ gives a topological direct sum
\begin{equation}\label{eq:primary}
 \mathcal{H}=\dotplus_{i=1}^s M_i,
 \qquad M_i=\ker\bigl((A-\lambda_i I)^{r_i}\bigr),
\end{equation}
of closed invariant subspaces that need not be mutually orthogonal.
To see that each $M_i$ is nonzero, put
\[
 P_i(z)=\prod_{k\ne i}(z-\lambda_k)^{r_k}.
\]
Since $\lambda_i\in\sigma(A)$, the spectral mapping theorem gives
$P_i(\lambda_i)\in\sigma(P_i(A))$. Thus $P_i(A)\ne0$ because
$P_i(\lambda_i)\ne0$. Moreover,
$(A-\lambda_i I)^{r_i}P_i(A)=0$, so the range of $P_i(A)$
is contained in $M_i$.

Writing $A_i=A|_{M_i}$ and
$N_i=A_i-\lambda_i I_{M_i}$, we have
\[
 A_i=\lambda_i I_{M_i}+N_i,\qquad N_i^{r_i}=0.
\]
Moreover, since $f_j(A)=\xi_j I$ for every
$j\in\Lambda$, the spectral mapping theorem gives
$f_j(\lambda_i)=\xi_j$ for every $j\in\Lambda$ and
$i=1,\ldots,s$. Consequently, $F(\lambda_i)=\xi\in L$
for every $i=1,\ldots,s$.

We claim that
\begin{equation}\label{eq:minvanish}
 N_i^{m_F(\lambda_i)}=0.
\end{equation}
Choose $j\in\Lambda$ attaining the minimum in the
definition of $m_F(\lambda_i)$. Since
$f_j(\lambda_i)=\xi_j$, we have the factorization
\[
 f_j(z)-\xi_j
 =(z-\lambda_i)^{m_F(\lambda_i)}h_i(z),
 \qquad h_i(\lambda_i)\ne0,
\]
where $h_i$ is holomorphic on $\Omega$.
By the block diagonal form of the resolvent of $A$,
the holomorphic functional calculus satisfies
$f_j(A_i)=f_j(A)|_{M_i}$. Hence, by \eqref{eq:fibre},
\[
 0=f_j(A_i)-\xi_j I_{M_i}
   =N_i^{m_F(\lambda_i)}h_i(A_i).
\]
Since $\sigma(A_i)=\{\lambda_i\}$, the spectral
mapping theorem gives
\[
 \sigma(h_i(A_i))=\{h_i(\lambda_i)\}.
\]
Thus $h_i(A_i)$ is invertible, which proves
\eqref{eq:minvanish}.

Since $\sigma(A)\subseteq\overline{\mathcal{W}(A)}\subseteq K$,
each $\lambda_i$ lies either on the boundary or in the interior of $K$.
Suppose first that $\lambda_i\in\partial K$ for some $i$.
By Lemma~\ref{lem:boundary},
\[
 M_i=\ker\bigl((A-\lambda_i I)^{r_i}\bigr)
 =\ker(A-\lambda_i I),
\]
and this nonzero subspace reduces $A$. It is therefore invariant
under $C^*(I,A)=\pi(\mathcal{C})$. Since $\pi$ is irreducible,
$M_i=\mathcal{H}$. Hence $A=\lambda_i I$ and $g(A)=g(\lambda_i)I$.

Suppose now that all $\lambda_i$ belong to $\operatorname{int}K$.
Since $F(\lambda_i)=\xi\in L$ for every $i$, condition~\eqref{eq:collision}
gives a common value $c=g(\lambda_i)$ for all $i$.
Fix $i$ and put $m=m_F(\lambda_i)$. The Taylor expansion of $g$
at $\lambda_i$ has the form
\[
 g(w)=g(\lambda_i)+\sum_{k=1}^{m-1}
 \frac{g^{(k)}(\lambda_i)}{k!}(w-\lambda_i)^k
 +(w-\lambda_i)^m q_i(w),
\]
where $q_i$ is holomorphic on $\Omega$.
Since $A_i-\lambda_i I_{M_i}=N_i$ and $N_i^m=0$
by \eqref{eq:minvanish}, the holomorphic functional calculus gives
\[
 g(A_i)=g(\lambda_i)I_{M_i}+
 \sum_{k=1}^{m-1}\frac{g^{(k)}(\lambda_i)}{k!}N_i^k.
\]
By \eqref{eq:order}, $g^{(k)}(\lambda_i)=0$ for $1\le k<m$.
Thus $g(A)|_{M_i}=g(A_i)=cI_{M_i}$ for every $i$,
and \eqref{eq:primary} yields $g(A)=cI$.

In either case, $\pi(g(a))=g(A)$ is scalar. Since $\pi$ was an arbitrary irreducible representation of $\mathcal{C}$, the characterization of central elements gives $g(a)\in Z(\mathcal{C})$. In particular, $g(a)$ is normal, which proves ($ii$).  

($ii$)$\Rightarrow$($iii$) is immediate. 

It remains to prove
($iii$)$\Rightarrow$($i$), which we do by contraposition.
Suppose first that \eqref{eq:collision} fails. Choose distinct
$z,w\in\operatorname{int}K$ with $F(z)=F(w)\in L$ and $g(z)\ne g(w)$.
Set
\[
 A_t=\begin{pmatrix}z&t\\0&w\end{pmatrix}\qquad(t>0).
\]
For later use, note that
\begin{equation}\label{eq:tube}
 \mathcal{W}(A_t)\subseteq[z,w]+\tfrac t2\overline{\mathbb{D}},
\end{equation}
where $[z,w]=\{(1-s)z+sw:0\le s\le1\}$ is the line segment joining $z$ and $w$, $\mathbb{D}=\{\lambda\in\mathbb{C}:|\lambda|<1\}$ is the open unit disc, and $X+Y=\{x+y:x\in X,\ y\in Y\}$ denotes the Minkowski sum of sets $X,Y\subseteq\mathbb{C}$. Indeed, for any unit vector $x=(x_1,x_2)\in\mathbb{C}^2$, we have
\[
 \langle A_t x,x\rangle
 =z|x_1|^2+w|x_2|^2+t x_2\overline{x_1}.
\]
Since $|x_1|^2+|x_2|^2=1$, the sum of the first two terms belongs to $[z,w]$, while
\[
 |t x_2\overline{x_1}|
 =t|x_1||x_2|
 \le \frac{t}{2}\bigl(|x_1|^2+|x_2|^2\bigr)
 =\frac{t}{2}.
\]
This proves \eqref{eq:tube}. The same calculation applies to a complex upper right entry $u$, with $|u|/2$ in place of $t/2$.

The segment $[z,w]$ is a compact subset of the open convex set $\operatorname{int} K$, so $[z,w]+\varepsilon\overline{\mathbb{D}}\subseteq K$ for some $\varepsilon>0$. Thus $\mathcal{W}(A_t)\subseteq K$ for $0<t\le2\varepsilon$. Since $z\ne w$, the matrix $A_t$ is diagonalizable.
More precisely,
\[
 A_t=S\begin{pmatrix}z&0\\0&w\end{pmatrix}S^{-1},
 \qquad
 S=\begin{pmatrix}1&\dfrac{t}{w-z}\\[4pt]0&1\end{pmatrix}.
\]
Hence, for every holomorphic function $h$ on $\Omega$,
the holomorphic functional calculus gives
\[
 h(A_t)
 =S\begin{pmatrix}h(z)&0\\0&h(w)\end{pmatrix}S^{-1}
 =\begin{pmatrix}
 h(z)&t\dfrac{h(z)-h(w)}{z-w}\\[4pt]
 0&h(w)
 \end{pmatrix}.
\]
Since $f_j(z)=f_j(w)$ for every $j\in\Lambda$, it
follows that $f_j(A_t)=f_j(z)I$. In particular,
each $f_j(A_t)$ is normal. Moreover, since
$C^*(I,f_j(A_t):j\in\Lambda)=\mathbb{C}I$, we have
\[
 \sigma((f_j(A_t))_{j\in\Lambda})
 =\{F(z)\}\subseteq L.
\]
On the other hand, $g(z)\ne g(w)$ implies that
$g(A_t)$ is an upper triangular matrix with a
nonzero off-diagonal entry. A normal triangular matrix is diagonal,
so $g(A_t)$ is nonnormal. This gives a counterexample to ($iii$).

Suppose now that \eqref{eq:order} fails at some
$z\in\operatorname{int}K$ with $F(z)\in L$. Put
\[
 k=\nu_g(z)<m_F(z).
\]
Then
\[
 g^{(r)}(z)=0\quad(1\le r<k),
 \qquad g^{(k)}(z)\ne0,
\]
whereas
\[
 f_j^{(r)}(z)=0
 \quad(1\le r\le k,\ j\in\Lambda).
\]
Let $J=J_{k+1}(0)$ be the nilpotent Jordan block
of order $k+1$ with ones on the superdiagonal.
Thus $J^k\ne0$ and $J^{k+1}=0$. Set
\[
 A_t=zI+tJ\qquad(t>0).
\]
Since $z\in\operatorname{int}K$ and $\|J\|=1$, we have
\[
 \mathcal{W}(A_t)
 \subseteq z+t\overline{\mathbb{D}}\subseteq K
\]
for sufficiently small $t>0$.

For every holomorphic function $h$ on $\Omega$,
Taylor expansion at $z$ gives
\[
 h(w)=\sum_{r=0}^{k}
 \frac{h^{(r)}(z)}{r!}(w-z)^r
 +(w-z)^{k+1}q(w),
\]
where $q$ is holomorphic on $\Omega$.
Since $(A_t-zI)^{k+1}=0$, the holomorphic
functional calculus yields
\[
 h(A_t)=h(z)I+
 \sum_{r=1}^{k}\frac{h^{(r)}(z)}{r!}t^rJ^r.
\]
Consequently, $f_j(A_t)=f_j(z)I$ for every
$j\in\Lambda$. In particular, each $f_j(A_t)$
is normal and, as in the preceding case,
\[
 \sigma((f_j(A_t))_{j\in\Lambda})
 =\{F(z)\}\subseteq L.
\]
On the other hand,
\[
 g(A_t)=g(z)I+
 \frac{g^{(k)}(z)}{k!}t^kJ^k.
\]
The second term is a nonzero nilpotent matrix,
hence nonnormal. Since adding a scalar multiple
of the identity preserves normality in both
directions, $g(A_t)$ is nonnormal. This gives a counterexample
to ($iii$) and completes the proof of
($iii$)$\Rightarrow$($i$).

\medskip 

For the fixed-size assertion, suppose that \eqref{eq:collision}
and \eqref{eq:finiteorder} hold and that $a\in M_n(\mathbb{C})$
satisfies the hypotheses in ($ii$). The commuting normal matrices
$b_j=f_j(a)$, $j\in\Lambda$, admit a simultaneous orthogonal
spectral decomposition
\[
 \mathbb{C}^n=\bigoplus_{\kappa=1}^N\mathcal{H}_\kappa,
 \qquad b_j|_{\mathcal{H}_\kappa}=\xi_{j,\kappa}I_{\mathcal{H}_\kappa}
 \quad(j\in\Lambda).
\]
Since each $b_j$ commutes with both $a$ and $a^*$, the joint
eigenspaces $\mathcal{H}_\kappa$ reduce $a$.

Fix $\kappa$ and put $A=a|_{\mathcal{H}_\kappa}$.
Restriction to $\mathcal{H}_\kappa$ maps every element of
$\mathcal{D}=C^*(I,b_j:j\in\Lambda)$ to a scalar multiple of
the identity and thus defines a character of $\mathcal{D}$.
Hence $\xi=(\xi_{j,\kappa})_{j\in\Lambda}$ belongs to the joint
spectrum and therefore to $L$. We have
\[
 f_j(A)=\xi_{j,\kappa}I_{\mathcal{H}_\kappa}\quad(j\in\Lambda),
 \qquad \mathcal{W}(A)\subseteq\mathcal{W}(a)\subseteq K.
\]
Thus the primary decomposition \eqref{eq:primary} and the
bound \eqref{eq:minvanish} apply to $A$.

By Lemma~\ref{lem:boundary}, each primary subspace corresponding
to a point of $\partial K$ is a reducing eigenspace of $A$.
The orthogonal projection onto such an eigenspace commutes with
$A$ and therefore leaves every other primary subspace invariant.
Since distinct primary subspaces have trivial intersection,
this projection vanishes on all the other primary subspaces.
Let $B$ and $U$ be the sets of indices $i$ for which $\lambda_i$
belongs to $\partial K$ and $\operatorname{int}K$, respectively.
We have the orthogonal decomposition
\[
 \mathcal{H}_\kappa=
 \left(\bigoplus_{i\in B}M_i\right)\oplus
 \left(\sum_{i\in U}M_i\right).
\]
The subspaces in the second sum need not be mutually orthogonal.

For each $\lambda_i\in\operatorname{int}K$, the nilpotent operator
$N_i$ acts on $M_i$, where $\dim M_i\le n$. Hence $N_i^n=0$,
which together with \eqref{eq:minvanish} gives
\[
 N_i^{\min\{m_F(\lambda_i),n\}}=0.
\]
The same Taylor expansion as above, now with
$m=\min\{m_F(\lambda_i),n\}$, gives
$g(A_i)=g(\lambda_i)I_{M_i}$ by \eqref{eq:finiteorder}.
Since $F(\lambda_i)=\xi\in L$ for every $i$, condition~\eqref{eq:collision}
makes these scalar values equal for all interior eigenvalues of $A$.
Consequently, $g(A)$ acts as a scalar on the sum of the interior
primary subspaces and as a scalar on each boundary eigenspace.
It follows that $g(A)$ is normal. Taking the orthogonal direct
sum over $\kappa$, we conclude that $g(a)$ is normal.

Conversely, if \eqref{eq:collision} fails, the first construction
gives a counterexample of order two. If \eqref{eq:finiteorder} fails
at $z$, then $k=\nu_g(z)<m_F(z)$ and $k<n$, so the second construction
gives a counterexample of order $k+1\le n$.
In either case, if the resulting matrix $A_t$ has order $n_0<n$,
replace it by $A_t\oplus zI_{n-n_0}$. Its numerical range is the convex
hull of $\mathcal{W}(A_t)$ and $\{z\}$, hence is contained in $K$.
Each $f_j$ still gives the scalar matrix $f_j(z)I_n$, while
$g(A_t)$ remains a nonnormal direct summand. This proves necessity
for matrices of order exactly $n$.
\end{proof}

For every matrix order $n\ge2$, the fibre condition
\eqref{eq:collision} is the same. Condition \eqref{eq:finiteorder}
involves only derivatives of orders less than $n$. This distinction
determines the least order at which a counterexample can occur.

\begin{corollary}\label{cor:dimension}
Under the hypotheses of Theorem~\ref{thm:transfer},
suppose that the implication in ($ii$) fails.
If \eqref{eq:collision} fails, the least order of a
matrix counterexample is $2$. Otherwise, the least
order is
\[
 1+\min\{\nu_g(z):z\in\operatorname{int}K,\ 
 F(z)\in L,\ \nu_g(z)<m_F(z)\}.
\]
\end{corollary}
\begin{proof}
For a matrix $a$ of order one, $g(a)$ is a scalar and hence normal. If
\eqref{eq:collision} fails, the construction in the
proof of Theorem~\ref{thm:transfer} gives a
counterexample of order two.

Suppose now that \eqref{eq:collision} holds.
Then \eqref{eq:order} fails. Put
\[
 k=\min\{\nu_g(z):z\in\operatorname{int}K,\ 
 F(z)\in L,\ \nu_g(z)<m_F(z)\}.
\]
The minimum exists because the set is a nonempty subset of $\mathbb{N}$.
For every integer $n$ with $2\le n\le k$, we have
\[
 \nu_g(z)\ge\min\{m_F(z),n\}
\]
whenever $z\in\operatorname{int}K$ and $F(z)\in L$.
Indeed, either $\nu_g(z)\ge m_F(z)$ or
$\nu_g(z)\ge k\ge n$. On the other hand, if $z_0$
is a point at which the minimum is attained, then
\[
 \nu_g(z_0)=k<\min\{m_F(z_0),k+1\}=k+1.
\]
Thus the fixed-size assertion of Theorem~\ref{thm:transfer}
excludes every order from $2$ through $k$ and gives a counterexample
of order $k+1$.
\end{proof}

\begin{example}
There is no universal finite bound on the matrix order needed to detect failure of normality transfer. For $m\ge2$, take $K=\Omega=\mathbb{C}$, $L=\mathbb{C}^2$, $F(z)=(z^m,z^{m+1})$, and $g(z)=z^{m-1}$. The map $F$ is injective on $\mathbb{C}$: for nonzero values this follows by taking the quotient of the two components, and the common zero is $0$. Away from $0$, $m_F(z)=1$. At $0$ we have $m_F(0)=m$ and $\nu_g(0)=m-1$. Hence the least matrix order at which transfer fails is $m$. In particular, for $m\ge3$, testing only matrices of order two is insufficient, even though $F$ is globally injective.
\end{example}

\begin{corollary}\label{cor:joint}
Let $\Omega,K,F,L$ be as in Theorem~\ref{thm:transfer}.
The following statements are equivalent.
\begin{enumerate}[\rm($i$)]
 \item For every $\xi\in L$, the set $F^{-1}(\xi)\cap\operatorname{int}K$
 has at most one point. Moreover, $F'(z)\ne0$ whenever
 $z\in\operatorname{int}K$ and $F(z)\in L$.
 \item For every element $a$ of a unital $C^*$-algebra with
 $V(a)\subseteq K$, if all $f_j(a)$ are normal and
 $\sigma((f_j(a))_{j\in\Lambda})\subseteq L$, then $a$ is normal.
 \item The implication in ($ii$) holds for every $2\times2$ matrix.
\end{enumerate}
\end{corollary}
\begin{proof}
Take $g(z)=z$ in Theorem~\ref{thm:transfer}. Then \eqref{eq:collision}
says that two interior points in the same fibre over $L$ must coincide.
Since $\nu_g(z)=1$, condition \eqref{eq:order} becomes $m_F(z)=1$
at each of the indicated points. This means that $f_j'(z)\ne0$
for at least one $j\in\Lambda$, which is precisely $F'(z)\ne0$.
Finally, $1\ge\min\{m_F(z),2\}$ is equivalent to $m_F(z)=1$.
Thus the criterion for matrices of order two is the same as that
for all unital $C^*$-algebras.
\end{proof}

\begin{corollary}\label{cor:single}
Let $\Omega$ and $K$ be as in Corollary~\ref{cor:joint}, and let $f$ be a nonconstant holomorphic function on $\Omega$. The following statements are equivalent.
\begin{enumerate}[\rm($i$)]
 \item $f$ is injective on $\operatorname{int} K$.
 \item For every element $a$ of any unital $C^*$-algebra with $V(a)\subseteq K$, normality of $f(a)$ implies normality of $a$.
 \item The implication in ($ii$) holds for every $2\times2$ matrix.
\end{enumerate}
\end{corollary}
\begin{proof}
Apply Corollary~\ref{cor:joint} to the one-function family $F=(f)$ and $L=\mathbb{C}$. If a holomorphic function is injective on an open set, its derivative is nonzero there. Thus the two conditions of that corollary are equivalent to injectivity on $\operatorname{int} K$ (with the condition understood vacuously when $\operatorname{int} K=\varnothing$).
\end{proof}

\begin{remark}
The criterion in Corollary~\ref{cor:single} concerns injectivity on the interior, not on $K$. In particular, it applies to $f(z)=z^2$ on the closed right half-plane, although $f(it)=f(-it)$ for all real $t$. It also applies when $f$ has critical points on $\partial K$. The proof accounts for these cases by showing that boundary eigenspaces are reducing and that their generalized eigenspaces coincide with the ordinary ones.
\end{remark}

\begin{example}\label{ex:exp}
Let $T\in\mathcal{B}(\mathcal{H})$, suppose $e^T$ is normal, and assume $\mathcal{W}(T)$ is contained in a horizontal closed strip of width $2\pi$, say $\{z:\gamma\le\operatorname{Im}z\le\gamma+2\pi\}$ with $\gamma\in\mathbb{R}$. If $e^z=e^w$, then $z-w\in2\pi i\mathbb{Z}$. For two interior points
of the strip, $|\operatorname{Im}(z-w)|<2\pi$, so $z=w$.
Corollary~\ref{cor:single} therefore gives normality of $T$. This is a numerical-range formulation in the context of the literature on normal operator logarithms (see \cite{Chi,Kur,Kur2}). To see that the width is optimal, choose two interior points $z,w$
of any wider strip with $w=z+2\pi i$. For sufficiently small $t>0$,
the matrix $A_t$ in \eqref{eq:tube} has numerical range in the strip.
It is nonnormal, yet $e^{A_t}=e^zI$ since $e^z=e^w$. The same conclusion holds in a unital $C^*$-algebra with its state numerical range in place of $\mathcal{W}(T)$.
\end{example}

The size of the indexing set does not affect the criterion in Theorem~\ref{thm:transfer}. The following proposition shows that, in fact, every family can be reduced to an at most countable subfamily without changing its generated operator algebras or its scalar fibre and order conditions.

\begin{proposition}\label{prop:countable}
Let $F=(f_j)_{j\in\Lambda}$ be a family of holomorphic functions on a domain $\Omega$, with at least one nonconstant member. There is an at most countable subset $\Lambda_0\subseteq\Lambda$ such that, for $F_0=(f_j)_{j\in\Lambda_0}$, the following hold:
\begin{enumerate}[\rm($i$)]
 \item For every $z,w\in\Omega$,
 \[
 F_0(z)=F_0(w)\quad\Longleftrightarrow\quad F(z)=F(w),
 \qquad m_{F_0}(z)=m_F(z).
 \]
 \item For every element $a$ of a unital $C^*$-algebra with $\sigma(a)\subseteq\Omega$,
 \[
 C^*(\mathbf{1},f_j(a):j\in\Lambda_0)
 =C^*(\mathbf{1},f_j(a):j\in\Lambda).
 \]
 In particular, all $f_j(a)$, $j\in\Lambda$, are normal if and only if all $f_j(a)$, $j\in\Lambda_0$, are normal.
\end{enumerate}
Moreover, for a prescribed set $L\subseteq\mathbb{C}^{\Lambda}$, the scalar conditions of Theorem~\ref{thm:transfer} are equivalent to those for $F_0$ and $L_0=F_0(F^{-1}(L))\subseteq\mathbb{C}^{\Lambda_0}$, where $F^{-1}(L)=\{z\in\Omega:F(z)\in L\}$.
\end{proposition}
\begin{proof}
Let $\mathcal{O}(\Omega)$ denote the algebra of holomorphic functions on $\Omega$, endowed with the topology of uniform convergence on compact subsets of $\Omega$. This space is second countable. Indeed, choose a compact exhaustion $(Q_n)_{n\in\mathbb{N}}$ of $\Omega$, meaning that every compact subset of $\Omega$ is contained in some $Q_n$. The restriction map embeds $\mathcal{O}(\Omega)$ topologically into the countable product of the spaces $C(Q_n)$ of complex-valued continuous functions with the supremum norm. By the Stone--Weierstrass theorem, complex polynomials in $z$ and
$\overline z$ are dense in $C(Q_n)$. Approximating their coefficients
by numbers in $\mathbb{Q}+i\mathbb{Q}$ gives a countable dense subset
of $C(Q_n)$. The product is second countable, as is its subspace $\mathcal{O}(\Omega)$.

Consequently, the set $\{f_j:j\in\Lambda\}$ has a countable dense subset in its relative topology. Choose indices $\Lambda_0$ for its members and include an index of a nonconstant function if necessary. For every $j\in\Lambda$, there is a sequence of members of $F_0$ converging to $f_j$ uniformly on compact subsets of $\Omega$. Point evaluations and evaluations of derivatives of every order are continuous in this topology, the latter by Cauchy's integral formula. Thus equality of all values at $z,w$ for members of $F_0$ implies equality for every member of $F$. Also, for every integer $k$ with $1\le k<m_{F_0}(z)$, all members of $F_0$ have zero $k$th derivative at $z$, and therefore so do all members of $F$. Hence $m_F(z)\ge m_{F_0}(z)$, while the opposite inequality follows from $\Lambda_0\subseteq\Lambda$. This proves ($i$).

For $a$ as in ($ii$), the holomorphic functional calculus is continuous from $\mathcal{O}(\Omega)$ to the ambient $C^*$-algebra in the norm topology. Indeed, uniform convergence on a fixed admissible contour surrounding $\sigma(a)$ gives norm convergence of the corresponding resolvent integrals. Therefore every $f_j(a)$ belongs to the closed algebra on the left in ($ii$), and the reverse inclusion is immediate. If all members of the subfamily are normal, the algebra they generate is commutative, since holomorphic functions of the same element commute and Fuglede's theorem applies. The equality of the two algebras then gives normality of every member of the full family. The converse is immediate.

Finally, if $F(z)\in L$, then $F_0(z)\in L_0$ by definition.
Conversely, if $F_0(z)\in L_0$, there exists $w\in\Omega$ with
$F(w)\in L$ and $F_0(w)=F_0(z)$. By ($i$), $F(z)=F(w)\in L$.
Thus the same points are tested for the two families. Part ($i$)
also shows that the tests for equality of values and orders of
vanishing agree at those points.
\end{proof}

\begin{remark}
For unrestricted normality transfer, one can replace the family $F$ by the closed unital subalgebra $\mathcal{S}$ of $\mathcal{O}(\Omega)$ generated by its members, where closure is taken in the topology of uniform convergence on compact subsets. If every $f_j(a)$ is normal, all these elements belong to $Z(C^*(\mathbf{1},a))$ by Fuglede's theorem. This centre is a norm-closed algebra, so continuity and multiplicativity of the holomorphic functional calculus give $u(a)\in Z(C^*(\mathbf{1},a))$ for every $u\in\mathcal{S}$. Conversely, normality of all $u(a)$, $u\in\mathcal{S}$, implies normality of all $f_j(a)$. The scalar conditions are unchanged as well: equality of the values at two points is preserved by algebraic operations and locally uniform limits, and vanishing of the first $m_F(z)-1$ derivatives at $z$ is preserved by the same operations, by Leibniz's rule and Cauchy's integral formula. The minimum cannot increase since every $f_j$ belongs to $\mathcal{S}$.
\end{remark}

\begin{example}\label{ex:infinite}
An infinite family may transfer normality although no finite subfamily does so universally. Take $K=\Omega=\mathbb{C}$ and $f_n(z)=e^{z/n}$ for $n\in\mathbb{N}$. If $e^{z/n}=e^{w/n}$ for all $n$, then $z-w\in 2\pi in\mathbb{Z}$ for all $n$, which forces $z=w$. Also $f_n'(z)=n^{-1}e^{z/n}\ne0$ for every $n$ and $z$. Thus Corollary~\ref{cor:joint}, with $L=\mathbb{C}^{\mathbb{N}}$, shows that normality of every $e^{a/n}$ implies normality of $a$. Alternatively, $n(e^{a/n}-\mathbf{1})\to a$ in norm, and the elements on the left are normal whenever $e^{a/n}$ is normal.

For a nonempty finite set $E\subseteq\mathbb{N}$, let $\ell$ be the least common multiple of the integers in $E$ and put
\[
 A=\begin{pmatrix}0&1\\0&2\pi i\ell\end{pmatrix}.
\]
The matrix $A$ is diagonalizable but nonnormal. Since $e^{2\pi i\ell/n}=1$ for $n\in E$, we have $e^{A/n}=I$ for every $n\in E$. Thus no finite subfamily of $(f_n)_{n\in\mathbb{N}}$ has the universal normality transfer property of the full family. On a fixed bounded convex set $K$, however, a single $f_n$ is
injective as soon as $2\pi n$ exceeds the diameter of $K$, since
distinct points with equal images are at least $2\pi n$ apart.
\end{example}

\bigskip

\section{Normal powers and orthogonal decomposition}\label{sec:powers}

\bigskip

We first apply the criterion to a single power. For each integer $m\ge1$ put
\[
 S_m=\{re^{i\phi}:r\ge0,\ |\phi|\le\pi/m\}.
\]
Thus $S_1=\mathbb{C}$, and $S_m$ is a closed convex sector for $m\ge2$.

\begin{corollary}\label{cor:power}
Let $m\ge2$ be an integer and let $K\subseteq\mathbb{C}$ be a nonempty
closed convex set. The implication
\[
 a^m\text{ normal},\quad V(a)\subseteq K
 \quad\Longrightarrow\quad a\text{ normal}
\]
holds for every element $a$ of every unital $C^*$-algebra if and only if
$z\mapsto z^m$ is injective on $\operatorname{int}K$.
In particular, if $a^m$ is normal and $V(e^{i\theta}a)\subseteq S_m$
for some $\theta\in\mathbb{R}$, then $a$ is normal.
\end{corollary}
\begin{proof}
The equivalence follows from Corollary~\ref{cor:single} with
$\Omega=\mathbb{C}$ and $f(z)=z^m$. If $z,w\in\operatorname{int}S_m$
and $z^m=w^m$, then $|z|=|w|$ and the difference of their arguments
belongs to $(2\pi/m)\mathbb{Z}$. Both arguments lie in
$(-\pi/m,\pi/m)$, so their difference is zero. Thus $z=w$.
Apply the equivalence to $e^{i\theta}a$, whose $m$th power
$e^{im\theta}a^m$ is normal. Multiplication by $e^{-i\theta}$
then gives normality of $a$.
\end{proof}

When $m=2$, there is a useful equivalent description. For a convex $K$, the map $z\mapsto z^2$ is injective on $\operatorname{int} K$ if and only if $0\notin\operatorname{int} K$. Indeed, two distinct points with equal square are antipodal, and the midpoint of two points of $\operatorname{int} K$ lies in $\operatorname{int} K$. Conversely, a neighbourhood of $0$ contains a pair of nonzero antipodal points. This recovers Putnam's theorem \cite{Put} upon taking $K=\overline{\mathcal{W}(T)}$.

\begin{remark}
For $m\ge3$, Corollary~\ref{cor:power} removes the compactness restriction in Kurepa's closed-sector result \cite[Theorem~5]{Kur}. It also requires neither invertibility nor exclusion of zero from the numerical range. The open-sector, invertible case is already contained in \cite[Theorem~4]{Kur}. The role of the boundary is exactly that described in Lemma~\ref{lem:boundary}.
\end{remark}

We next prescribe several normal powers without imposing any
restriction on the numerical range. The common divisors of the
exponents determine the fibres away from zero, while the smallest
exponent determines the order of vanishing at zero.

\begin{corollary}\label{cor:universal-powers}
Let $p_1,\ldots,p_r,k$ be positive integers. The implication
\[
 a^{p_j}\text{ normal for all }j\ \Longrightarrow\ a^k\text{ normal}
\]
holds for every element of every unital $C^*$-algebra if and only if $\gcd(p_1,\ldots,p_r)\mid k$ and $k\ge\min_j p_j$. If $\gcd(p_1,\ldots,p_r)\nmid k$, the least matrix order of a counterexample is $2$. If $\gcd(p_1,\ldots,p_r)\mid k$ but $k<\min_j p_j$, it is $k+1$.
\end{corollary}
\begin{proof}
Put $d=\gcd(p_1,\ldots,p_r)$ and $s=\min_j p_j$. Apply
Theorem~\ref{thm:transfer} with $K=\Omega=\mathbb{C}$,
$L=\mathbb{C}^r$, $f_j(z)=z^{p_j}$ and $g(z)=z^k$.

For $z,w\ne0$, put $\omega=w/z$. Then $F(z)=F(w)$ if and only if
$\omega^{p_j}=1$ for every $j$. By B\'ezout's identity, there exist
integers $u_1,\ldots,u_r$ such that $d=\sum_{j=1}^r u_jp_j$.
It follows that
\[
 \omega^d=\prod_{j=1}^r(\omega^{p_j})^{u_j}=1.
\]
Conversely, $\omega^d=1$ implies $\omega^{p_j}=1$ for every $j$,
since $d\mid p_j$. The fibre through zero is $\{0\}$. Thus
\eqref{eq:collision} requires $\omega^k=1$ for every $d$th root
of unity $\omega$. Taking $\omega=e^{2\pi i/d}$ shows that
this is equivalent to $d\mid k$.

For $z\ne0$, each $f_j'(z)$ is nonzero, so $m_F(z)=1$.
At zero, $m_F(0)=s$ and $\nu_g(0)=k$. Hence \eqref{eq:order}
is equivalent to $k\ge s$. If $d\nmid k$, the fibre condition
fails. If $d\mid k$ and $k<s$, the only failure occurs at zero
and has $\nu_g(0)=k$. Corollary~\ref{cor:dimension} therefore
gives the least orders $2$ and $k+1$, respectively.
\end{proof}

\begin{corollary}\label{cor:entirepowers}
Let $p_1,\ldots,p_r$ be positive integers. For an entire function $g$, the implication
\[
 a^{p_j}\text{ normal for all }j\ \Longrightarrow\ g(a)\text{ normal}
\]
holds for every element $a$ of every unital $C^*$-algebra if and only if there exists an entire function $h$ such that
\begin{equation}\label{eq:entirepowers}
 g(z)=g(0)+z^{\min_j p_j}\,h\bigl(z^{\gcd(p_1,\ldots,p_r)}\bigr),\qquad z\in\mathbb{C}.
\end{equation}
\end{corollary}
\begin{proof}
Put $d=\gcd(p_1,\ldots,p_r)$ and $s=\min_j p_j$.
As in the proof of Corollary~\ref{cor:universal-powers}, the fibre
condition for $F(z)=(z^{p_1},\ldots,z^{p_r})$ is
\[
 g(\omega z)=g(z)\qquad(z\in\mathbb{C},\ \omega^d=1).
\]
Write $g(z)=\sum_{k=0}^\infty c_kz^k$. Taking $\omega=e^{2\pi i/d}$
and comparing Taylor coefficients gives
$(\omega^k-1)c_k=0$ for every $k$. Thus only multiples of $d$
can occur as exponents of nonzero terms. The order condition
is automatic off zero and requires $c_k=0$ for $1\le k<s$.

Since $d\mid s$, the permitted positive exponents are precisely
$s,s+d,s+2d,\ldots$. Consequently,
\[
 g(z)-g(0)=z^s\sum_{j=0}^\infty c_{s+jd}(z^d)^j.
\]
The series $h(w)=\sum_{j=0}^\infty c_{s+jd}w^j$ defines an entire
function. Indeed, for any $R>0$, setting $r_0=R^{1/d}$ gives
\[
 \sum_{j=0}^\infty |c_{s+jd}|R^j
 \le r_0^{-s}\sum_{k=0}^\infty |c_k|r_0^k<\infty.
\]
Conversely, \eqref{eq:entirepowers} gives $g(\omega z)=g(z)$
whenever $\omega^d=1$, since $d\mid s$. It also gives
$\nu_g(0)\ge s$, including the case $h=0$. Both conditions of
Theorem~\ref{thm:transfer} are therefore satisfied.
\end{proof}

The preceding two corollaries also hold for any nonempty set $P\subseteq\mathbb{N}$ of prescribed exponents, with $\gcd P$ and $\min P$ in place of $\gcd(p_1,\ldots,p_r)$ and $\min_j p_j$. Indeed, $\gcd P$ is the greatest positive integer dividing every member of $P$ and equals the greatest common divisor of a finite subset of $P$. This follows because the ideal of $\mathbb{Z}$ generated by $P$ is generated by $\gcd P$, which is a finite integer combination of members of $P$. Thus the fibre and order calculations in the proofs are unchanged for the full family $(z^p)_{p\in P}$. Unlike the exponential family in Example~\ref{ex:infinite}, the scalar conditions for powers can always be recovered from finitely many members, by choosing a finite subset with the same greatest common divisor and including $\min P$.

For two prescribed normal powers, an orthogonal decomposition
identifies the obstruction to normality of the power corresponding
to their greatest common divisor. Recall that the ascent of $T\in\mathcal{B}(\mathcal{H})$ is defined by
\[
 \operatorname{asc}(T)=\min\{j\in\mathbb{N}_0:\ker T^j=\ker T^{j+1}\},
\]
with $\min\varnothing=\infty$ and $T^0=I$. In particular, $\operatorname{asc}(T)=0$ if and only if $T$ is injective.

\begin{theorem}\label{thm:two}
Let $T\in\mathcal{B}(\mathcal{H})$ and let $p,q\ge1$ be integers. The following statements are equivalent.
\begin{enumerate}[\rm($i$)]
 \item Both $T^p$ and $T^q$ are normal.
 \item There exists an orthogonal decomposition $T=T_0\oplus T_1$ such that $T_0^{\min\{p,q\}}=0$ and $T_1^{\gcd(p,q)}$ is normal.
\end{enumerate}
When these conditions hold, the decomposition in ($ii$) can be chosen canonically as
\begin{equation}\label{eq:decomp}
 \mathcal{H}=\ker T^p\oplus(\ker T^p)^\perp,
\end{equation}
where $T_0$ acts on $\ker T^p$ and $T_1$ acts on its orthogonal
complement. Then $T_1$ is injective,
$\ker T^p=\ker T^q=\ker T^{\min\{p,q\}}$, and
\[
 C^*\bigl(I,\,0\oplus T_1^{\gcd(p,q)}\bigr)=C^*(I,T^p,T^q).
\]
Moreover,
\begin{equation}\label{eq:exactpowers}
 T^k\text{ is normal}\quad\Longleftrightarrow\quad
 T_0^k=0\text{ and }T_1^{\gcd(p,q,k)}\text{ is normal}\qquad(k\ge1).
\end{equation}
\end{theorem}
\begin{proof}
Put $d=\gcd(p,q)$ and $s=\min\{p,q\}$.

($i$)$\Rightarrow$($ii$). Since $T$ commutes with the normal
operator $T^p$, Fuglede's theorem gives $T(T^p)^*=(T^p)^*T$.
Taking adjoints shows that $T^*$ also commutes with $T^p$.
Hence $\ker T^p$ is invariant under both $T$ and $T^*$.
Write $T=T_0\oplus T_1$ relative to \eqref{eq:decomp}.
Then $T_0^p=0$ and $T_1^p$ is injective, so $T_1$ is injective.
The restriction $T_0^q$ is normal and $(T_0^q)^p=0$.
A normal nilpotent operator is zero, so $T_0^q=0$ as well.
Thus $T_0^s=0$. Since all positive powers of $T_1$ are injective,
$\ker T^p=\ker T^q=\ker T^s$.

We show that $R^d$ is normal whenever $R$ is injective and
$R^p,R^q$ are normal. Choose positive integers $u,v$ such that
$up-vq=d$. Such a pair is obtained by adding a sufficiently large
multiple of $(q/d,p/d)$ to an integer solution given by B\'ezout's
identity. Put
\[
 X=R^d,\qquad B=R^{vq},\qquad C=R^{up}=BX.
\]
Both $B$ and $C$ are normal. Since $X$ commutes with $B$,
Fuglede's theorem shows that it also commutes with $B^*$.
Consequently, $X$ and $X^*$ commute with both $B$ and $B^*$, and
\[
 0=C^*C-CC^*=B^*B(X^*X-XX^*).
\]
Now $\ker(B^*B)=\ker B=\{0\}$, so $X^*X=XX^*$.
Applying this argument to $R=T_1$ proves ($ii$).

($ii$)$\Rightarrow$($i$). We have $T_0^p=T_0^q=0$, while
$T_1^p$ and $T_1^q$ are powers of the normal operator $T_1^d$.
Thus both $T^p$ and $T^q$ are normal.

For the canonical decomposition, put $D=0\oplus T_1^d$.
Then $D$ is normal and
\[
 D^{p/d}=T^p,\qquad D^{q/d}=T^q.
\]
In particular, $C^*(I,T^p,T^q)\subseteq C^*(I,D)$.
For the reverse inclusion, the functions $\lambda\mapsto\lambda^{p/d}$
and $\lambda\mapsto\lambda^{q/d}$ separate the points of $\sigma(D)$.
Indeed, if two nonzero points have the same values under both functions,
their quotient is a root of unity of order dividing both $p/d$ and
$q/d$, hence equals one. Zero is distinguished from every nonzero point
by either function. By the Stone--Weierstrass theorem, polynomials
in these two functions and their complex conjugates approximate
$\lambda\mapsto\lambda$ uniformly on $\sigma(D)$. The continuous
functional calculus now gives $D\in C^*(I,T^p,T^q)$.

Finally, $T^k=T_0^k\oplus T_1^k$ is normal if and only if both
summands are normal. The first is nilpotent, so it must vanish
if it is normal. If $T_1^k$ is normal, the argument for injective
operators applied to $T_1$ with exponents $d,k$ gives normality of
$T_1^{\gcd(d,k)}$. Conversely, $T_1^k$ is a power of this operator.
Since $\gcd(d,k)=\gcd(p,q,k)$, this proves \eqref{eq:exactpowers}.
\end{proof}

\begin{remark}\label{rem:asc}
Suppose that the conditions of Theorem~\ref{thm:two} hold, and
put $d=\gcd(p,q)$ and $s=\min\{p,q\}$. In the canonical decomposition,
$T_1$ is injective and $T_0^s=0$. Thus
\[
 \ker T^j=\ker T_0^j\oplus\{0\}\quad(j\ge1),
 \qquad \ker T^j=\ker T^p\quad(j\ge s).
\]
In particular, $\operatorname{asc}(T)\le s$.
Once two successive kernels agree, all subsequent kernels agree,
as follows by taking inverse images under $T$. Hence
$\operatorname{asc}(T)\le d$ exactly when $\ker T^d=\ker T^p$,
or equivalently $T_0^d=0$. Since $T_1^d$ is normal and $T_0^d$
is nilpotent, we obtain
\[
 T^d\text{ is normal}\quad\Longleftrightarrow\quad
 \operatorname{asc}(T)\le d.
\]
For coprime $p,q$ this characterizes normality of $T$ itself.
\end{remark}

\bigskip

\section{Numerical range criteria on an arbitrary power}\label{sec:arbitrary}

\bigskip

We now combine the geometric criterion with Theorem~\ref{thm:two}. If $T^p$ is normal, then $(T^q)^{p/\gcd(p,q)}$ is normal.
The next theorem determines exactly which closed convex constraints
on $\mathcal{W}(T^q)$ force $T^q$ itself to be normal.

\begin{theorem}\label{thm:convexpower}
Let $p\ge2$ and $q\ge1$ be integers, and let $K\subseteq\mathbb{C}$ be a nonempty closed convex set. The following statements are equivalent.
\begin{enumerate}[\rm($i$)]
 \item The map $z\mapsto z^{p/\gcd(p,q)}$ is injective on $\operatorname{int} K$.
 \item For every complex Hilbert space $\mathcal{H}$ and every $T\in\mathcal{B}(\mathcal{H})$, if $T^p$ is normal and $\mathcal{W}(T^q)\subseteq K$, then $T^q$ is normal.
 \item Statement ($ii$) holds for every invertible $2\times2$ matrix $T$.
\end{enumerate}
Under these conditions, every operator $T$ as in ($ii$) has the canonical decomposition \eqref{eq:decomp}, with $T_0^{\min\{p,q\}}=0$ and $T_1^{\gcd(p,q)}$ normal. For every $T$ with $T^p$ normal, these conditions also yield
\begin{equation}\label{eq:equiv}
 \mathcal{W}(T^q)\subseteq K\quad\Longleftrightarrow\quad
 T^q\text{ is normal and }\sigma(T^q)\subseteq K.
\end{equation}
\end{theorem}
\begin{proof}
Put $d=\gcd(p,q)$ and $m=p/d$.

($i$)$\Rightarrow$($ii$). If $m=1$, then $p\mid q$, so
$T^q=(T^p)^{q/p}$ is normal. Suppose $m\ge2$. We have
\[
 (T^q)^m=(T^p)^{q/d},\qquad
 V(T^q)=\overline{\mathcal{W}(T^q)}\subseteq K.
\]
The power $(T^p)^{q/d}$ is normal, and the inclusion follows from the
closedness of $K$. By ($i$), Corollary~\ref{cor:power} applies to
$T^q$ and gives its normality.

($ii$)$\Rightarrow$($iii$) is immediate.

($iii$)$\Rightarrow$($i$). Suppose $m\ge2$ and there exist distinct points $z,w\in\operatorname{int} K$ with $z^m=w^m$. Then $z,w\ne0$ and $w/z$ is an $m$th root of unity. Choose $\alpha\in\mathbb{C}$ with $\alpha^q=z$. The map $\zeta\mapsto\zeta^q$ sends the group of $p$th roots of unity onto the group of $m$th roots of unity. Indeed, the image of a primitive $p$th root has order $p/\gcd(p,q)=m$. Thus there is $\zeta$ with $\zeta^p=1$ and $\zeta^q=w/z$. Put $\beta=\alpha\zeta$. Then $\alpha\ne\beta$, $\alpha^p=\beta^p$, and $\beta^q=w$. For $t>0$ let
\[
 T_t=\begin{pmatrix}\alpha&t\\0&\beta\end{pmatrix}.
\]
Since $\alpha$ and $\beta$ are distinct and nonzero, $T_t$ is
diagonalizable and invertible. Applying the triangular matrix formula
from the proof of Theorem~\ref{thm:transfer} to the powers $p$ and $q$
gives $T_t^p=\alpha^p I$ and
\[
 T_t^q=\begin{pmatrix}z&t\dfrac{z-w}{\alpha-\beta}\\[2pt]0&w\end{pmatrix}.
\]
The upper right entry is nonzero, so $T_t^q$ is nonnormal.
Since $[z,w]$ is a compact subset of $\operatorname{int}K$, choose
$\varepsilon>0$ such that $[z,w]+\varepsilon\overline{\mathbb{D}}\subseteq K$.
The estimate \eqref{eq:tube} gives
\[
 \mathcal{W}(T_t^q)\subseteq [z,w]+
 \frac{t|z-w|}{2|\alpha-\beta|}\overline{\mathbb{D}}\subseteq K
 \quad\text{if}\quad
 0<t\le\frac{2\varepsilon|\alpha-\beta|}{|z-w|}.
\]
This contradicts ($iii$). When $m=1$, ($i$) holds automatically.

Under these equivalent conditions, ($ii$) and Theorem~\ref{thm:two}
give the canonical decomposition whenever $T^p$ is normal and
$\mathcal{W}(T^q)\subseteq K$. In this case
$\sigma(T^q)\subseteq\overline{\mathcal{W}(T^q)}\subseteq K$.
Conversely, if $T^q$ is normal and $\sigma(T^q)\subseteq K$, then
the spectral theorem and convexity of $K$ give
\[
 \overline{\mathcal{W}(T^q)}=\operatorname{conv}\sigma(T^q)\subseteq K.
\]
This proves \eqref{eq:equiv}.
\end{proof}

We now specialize to sectors with vertex at the origin. For a
fixed pair of exponents, we also determine which further powers
must be normal for every operator satisfying the sector condition.

\begin{theorem}\label{thm:sector}
Let $T\in\mathcal{B}(\mathcal{H})$, and let $p\ge2$ and $q\ge1$ be integers. Suppose $T^p$ is normal and, for some $\theta\in\mathbb{R}$,
\begin{equation}\label{eq:sector}
 \mathcal{W}(e^{i\theta}T^q)\subseteq S_{p/\gcd(p,q)}.
\end{equation}
Then the following hold.
\begin{enumerate}[\rm($i$)]
 \item $T^q$ is normal and $T$ has the canonical orthogonal decomposition $T=T_0\oplus T_1$ on $\ker T^p\oplus(\ker T^p)^\perp$, where $T_0^{\min\{p,q\}}=0$, $T_1$ is injective, and $T_1^{\gcd(p,q)}$ is normal.
 \item $\operatorname{asc}(T)\le\min\{p,q\}$, and $T^{\gcd(p,q)}$ is normal if and only if $\operatorname{asc}(T)\le\gcd(p,q)$.
 \item For fixed $p,q$, the positive integers $k$ for which $T^k$ is normal for all $\mathcal{H}$ and all $T$ satisfying the hypotheses are precisely those satisfying $\gcd(p,q)\mid k$ and $k\ge\min\{p,q\}$.
 \item If $p/\gcd(p,q)\ge3$, the sector opening $2\pi\gcd(p,q)/p$ is optimal for the normality conclusion on $T^q$ (and also on $T_1^{\gcd(p,q)}$), even for invertible $2\times2$ matrices. If $p/\gcd(p,q)=2$, the conclusion holds with $S_2$ replaced by any closed sector of opening strictly less than $2\pi$, but not by the whole plane. If $p\mid q$, no angular restriction is required.
\end{enumerate}
\end{theorem}
\begin{proof}
Put $d=\gcd(p,q)$, $m=p/d$ and $s=\min\{p,q\}$.

($i$) Put $K=e^{-i\theta}S_m$. Since
$\mathcal{W}(e^{i\theta}T^q)=e^{i\theta}\mathcal{W}(T^q)$,
condition \eqref{eq:sector} is equivalent to $\mathcal{W}(T^q)\subseteq K$.
For $m\ge2$, rotation by $e^{i\theta}$ preserves equality of $m$th
powers and maps $\operatorname{int}K$ onto $\operatorname{int}S_m$.
The injectivity proved in Corollary~\ref{cor:power} therefore applies.
For $m=1$ the power map is the identity. Theorem~\ref{thm:convexpower}
now gives both normality of $T^q$ and the stated decomposition.

($ii$) Since $T^p$ and $T^q$ are normal, both assertions follow from
Remark~\ref{rem:asc}.

($iii$) If $d\mid k$ and $k\ge s$, then $T_0^k=0$ and $T_1^k$ is a power of $T_1^d$, so $T^k$ is normal. 

To prove necessity, suppose first that $1\le k<s$. Take $T=J_s(0)$.
Then $T^p=T^q=0$, so \eqref{eq:sector} holds, whereas $T^k$ is a
nonzero nilpotent matrix and hence is nonnormal.

Suppose next that $d\nmid k$. Then $d\ge2$. Let $\omega=e^{2\pi i/d}$ and take
\[
 T=\begin{pmatrix}1&1\\0&\omega\end{pmatrix}.
\]
For every positive integer $j$,
\[
 T^j=\begin{pmatrix}
 1 & (1-\omega^j)/(1-\omega)\\
 0 & \omega^j
 \end{pmatrix}.
\]
Since $d$ divides both $p$ and $q$, we have $T^p=T^q=I$ and
\eqref{eq:sector} holds with $\theta=0$. But $\omega^k\ne1$, so
$T^k$ is triangular with a nonzero off-diagonal entry and is
therefore nonnormal.

($iv$) First assume $m\ge3$. For any proposed larger opening $\gamma>2\pi/m$ (with $\gamma\le2\pi$), choose $\delta$ with $2\pi/m<\delta<\min\{\gamma,\pi\}$. The closed sector of opening $\delta$ centred on the positive real axis is convex, and its interior contains the two points $e^{i\pi/m}$ and $e^{-i\pi/m}$, with equal $m$th power. The counterexample in the proof of Theorem~\ref{thm:convexpower} shows that $T^q$ need not be normal even for invertible $T\in M_2(\mathbb{C})$ with $T^p$ scalar. For this invertible $T$ the canonical decomposition has $T_1=T$.
If $T_1^d$ were normal, then $T^q=(T_1^d)^{q/d}$ would be normal as well. Since $\delta<\gamma$, this proves sharpness for every larger opening, including nonconvex sectors.

If $m=2$, suppose that $\mathcal{W}(e^{i\theta}T^q)$ lies in a closed
sector of opening less than $2\pi$. Then the closed convex set
$K=\overline{\mathcal{W}(T^q)}$ lies in a rotation of that sector.
No disc centred at zero is contained in it, so $0\notin\operatorname{int}K$.
Two distinct points with the same square would be antipodal and
their midpoint would be zero. By convexity of $\operatorname{int}K$,
such points cannot both lie there. Theorem~\ref{thm:convexpower}
therefore gives normality of $T^q$. For $K=\mathbb{C}$ the square map
fails the injectivity test, so the same theorem gives an invertible
$2\times2$ counterexample. Finally, $m=1$ means $p\mid q$, in which
case $T^q$ is a power of $T^p$.
\end{proof}

\begin{corollary}\label{cor:coprime}
Let $T\in\mathcal{B}(\mathcal{H})$ and let $p\ge2$ and $q\ge1$
be coprime integers. Suppose that $T^p$ is normal and that $\mathcal{W}(e^{i\theta}T^q)\subseteq S_p$ for some $\theta\in\mathbb{R}$. Then $T=T_0\oplus T_1$ with $T_0^{\min\{p,q\}}=0$ and $T_1$ normal. In particular, $T$ is normal if and only if $\operatorname{asc}(T)\le1$. For $q=1$, $T$ is always normal, with no ascent assumption. For every admissible $q\ge2$, the ascent condition for normality of $T$ cannot be dropped.
\end{corollary}
\begin{proof}
Since $\gcd(p,q)=1$, parts ($i$) and ($ii$) of
Theorem~\ref{thm:sector} give the decomposition and the equivalence
between normality of $T$ and $\operatorname{asc}(T)\le1$.
If $q=1$, then $T_0^{\min\{p,q\}}=T_0=0$, so $T$ is normal.
For $q\ge2$, take $T=J_2(0)$. Both $T^p$ and $T^q$ vanish, so
the sector condition holds, but $\operatorname{asc}(T)=2$ and
$T$ is nonnormal.
\end{proof}

\begin{corollary}\label{cor:putnam}
Let $T\in\mathcal{B}(\mathcal{H})$ and let $q$ be a positive odd integer. Suppose that $T^2$ is normal and $0\notin\operatorname{int}\overline{\mathcal{W}(T^q)}$. Then $T=T_0\oplus T_1$ on the canonical decomposition, with $T_0^{\min\{2,q\}}=0$ and $T_1$ normal. In particular, $T$ is normal if and only if $\operatorname{asc}(T)\le1$. If $q=1$, this recovers Putnam's theorem without any ascent assumption.
\end{corollary}
\begin{proof}
Put $K=\overline{\mathcal{W}(T^q)}$. Since $K$ is convex and
$0\notin\operatorname{int}K$, the square map is injective on
$\operatorname{int}K$. As $q$ is odd, $\gcd(2,q)=1$.
Theorem~\ref{thm:convexpower} with $p=2$ therefore gives normality
of $T^q$ and the stated decomposition. The equivalence follows
from Remark~\ref{rem:asc}. When $q=1$, the nilpotent summand
vanishes since $\min\{2,q\}=1$.
\end{proof}

\begin{remark}
Write $d=\gcd(p,q)$ and $m=p/d$. For $m\ge3$, the critical sector in Theorem~\ref{thm:sector} has opening $2\pi/m=2\pi d/p$. The increase with $d$ is a consequence of the exponent in the normal power of $T^q$. When $d>1$, the matrix in the proof of part ($iii$) with $k=1$ is nonnormal even though $T^p=T^q=I$ and $\mathcal{W}(T^q)=\{1\}$. Thus the conclusion concerning $T_1^d$ is the natural replacement for normality of $T_1$.
\end{remark}

\bigskip

\section{Essential normality and further consequences}\label{sec:essential}

\bigskip

For an infinite-dimensional Hilbert space $\mathcal{H}$, let
$\mathcal{K}(\mathcal{H})$ be the ideal of compact operators and let
\[
 \rho:\mathcal{B}(\mathcal{H})\longrightarrow
 \mathcal{B}(\mathcal{H})/\mathcal{K}(\mathcal{H})
\]
be the quotient map onto the Calkin algebra. We write
$\mathcal W_{\mathrm{e}}(T)=V(\rho(T))$ for the essential numerical
range of $T$. Since
\[
 \rho(T)^*\rho(T)-\rho(T)\rho(T)^*=\rho(T^*T-TT^*),
\]
$T$ is essentially normal, that is, $T^*T-TT^*$ is compact,
if and only if $\rho(T)$ is normal. We show that passing to the
quotient leaves both scalar conditions of the transfer theorem unchanged.

\begin{corollary}\label{cor:ess}
Let $\Omega,K,F,g,L$ be as in Theorem~\ref{thm:transfer}.
The following statements are equivalent.
\begin{enumerate}[\rm($i$)]
 \item Conditions \eqref{eq:collision} and \eqref{eq:order} hold.
 \item For every infinite-dimensional Hilbert space $\mathcal{H}$
 and every $T\in\mathcal{B}(\mathcal{H})$ with $\sigma(T)\subseteq\Omega$
 and $\mathcal W_{\mathrm{e}}(T)\subseteq K$, if each $f_j(T)$ is
 essentially normal and
 \[
  \sigma((\rho(f_j(T)))_{j\in\Lambda})\subseteq L,
 \]
 then $g(T)$ is essentially normal.
\end{enumerate}
\end{corollary}
\begin{proof}
($i$)$\Rightarrow$($ii$). Put $a=\rho(T)$. We have
$\sigma(a)\subseteq\sigma(T)\subseteq\Omega$ and
$V(a)=\mathcal W_{\mathrm{e}}(T)\subseteq K$.
The holomorphic functional calculus gives
\[
 f_j(a)=\rho(f_j(T))\quad(j\in\Lambda),\qquad g(a)=\rho(g(T)).
\]
Thus the $f_j(a)$ are normal and their joint spectrum is contained
in $L$. Applying Theorem~\ref{thm:transfer} in the Calkin algebra
gives normality of $g(a)$, hence essential normality of $g(T)$.

($ii$)$\Rightarrow$($i$). Suppose that one of the two scalar
conditions fails. The proof of Theorem~\ref{thm:transfer} gives
a matrix $A\in M_n(\mathbb{C})$ with $\mathcal{W}(A)\subseteq K$,
$f_j(A)=\xi_j I_n$ for every $j\in\Lambda$ and
$\xi=(\xi_j)_{j\in\Lambda}\in L$, while $g(A)$ is nonnormal.

On $\mathcal{H}=\bigoplus_{\ell=1}^\infty\mathbb{C}^n$, define
\[
 \Phi(B)=\bigoplus_{\ell=1}^\infty B\qquad(B\in M_n(\mathbb{C})),
 \qquad T=\Phi(A).
\]
The map $\Phi$ is a unital $*$-homomorphism. If $B\ne0$, choose a
unit vector $x$ with $Bx\ne0$ and place a copy of $x$ in the $\ell$th summand and zeros elsewhere to
obtain a unit vector $x_\ell$ for each $\ell\ge1$. The vectors $\Phi(B)x_\ell$
are pairwise orthogonal and have the same positive norm. Thus
$\Phi(B)$ is not compact, and $\rho\circ\Phi$ is injective.

Since $\sigma(T)\subseteq\sigma(A)\subseteq K\subseteq\Omega$,
all the functions in the statement are defined at $T$. Preservation
of the state numerical range under injective unital $*$-homomorphisms
gives
\[
 \mathcal W_{\mathrm{e}}(T)=V((\rho\circ\Phi)(A))
 =V(A)=\mathcal{W}(A)\subseteq K.
\]
Moreover, $\rho(f_j(T))=(\rho\circ\Phi)(f_j(A))=\xi_j\mathbf{1}$
for all $j$, so the joint spectrum is $\{\xi\}\subseteq L$.
On the other hand,
\[
 \rho\bigl(g(T)^*g(T)-g(T)g(T)^*\bigr)
 =(\rho\circ\Phi)\bigl(g(A)^*g(A)-g(A)g(A)^*\bigr)\ne0
\]
by injectivity. This contradicts ($ii$).
\end{proof}

\begin{corollary}\label{cor:esspower}
Let $\mathcal{H}$ be an infinite-dimensional Hilbert space,
let $T\in\mathcal{B}(\mathcal{H})$ and let $p\ge2$ and $q\ge1$ be
integers. If $T^p$ is essentially normal and $\mathcal{W}_{\mathrm{e}}(e^{i\theta}T^q)\subseteq S_{p/\gcd(p,q)}$ for some $\theta\in\mathbb{R}$, then $T^q$ is essentially normal. Moreover, for every positive integer $k$, the power $T^k$ is essentially normal whenever $\gcd(p,q)\mid k$ and $k\ge\min\{p,q\}$.
\end{corollary}
\begin{proof}
Put $d=\gcd(p,q)$, $m=p/d$ and $a=\rho(T)$.
Since $a^p=\rho(T^p)$ is normal, so is
\[
 (e^{i\theta}a^q)^m=e^{im\theta}(a^p)^{q/d}.
\]
If $m\ge2$, then
\[
 V(e^{i\theta}a^q)=\mathcal W_{\mathrm{e}}(e^{i\theta}T^q)\subseteq S_m,
\]
so Corollary~\ref{cor:power} gives normality of $a^q$.
If $m=1$, then $a^q=(a^p)^{q/p}$ is already normal.
Thus $T^q$ is essentially normal. Applying
Corollary~\ref{cor:universal-powers} to the two normal powers
$a^p$ and $a^q$ shows that $a^k=\rho(T^k)$ is normal whenever
$d\mid k$ and $k\ge\min\{p,q\}$.
\end{proof}

\begin{remark}
For fixed $p,q$, the restrictions on $k$ in
Corollary~\ref{cor:esspower} are necessary if the conclusion is to
hold for every $T$ satisfying its hypotheses. Indeed, take the matrix
$A$ from the proof of Theorem~\ref{thm:sector}~($iii$) for an excluded
exponent $k$ and put $T=\Phi(A)$ as in the proof of Corollary~\ref{cor:ess}.
For each positive integer $j$, injectivity of $\rho\circ\Phi$ gives
\[
 T^j\text{ essentially normal}\ \Longleftrightarrow\
 A^j\text{ normal},\qquad
 \mathcal W_{\mathrm{e}}(T^j)=\mathcal{W}(A^j).
\]
Thus $T$ satisfies the hypotheses but $T^k$ is not essentially normal.

The same construction transfers the angular counterexamples in
Theorem~\ref{thm:sector}~($iv$) to the Calkin algebra.
Consequently, if $p/\gcd(p,q)\ge3$, the opening
$2\pi\gcd(p,q)/p$ is optimal. If $p/\gcd(p,q)=2$, any closed sector
of opening less than $2\pi$ still suffices. Indeed, the compact
convex set $\mathcal W_{\mathrm{e}}(T^q)$ then does not contain zero in its
interior, so Corollary~\ref{cor:power} applies to $\rho(T)^q$ with
exponent two. The whole plane does not suffice. If $p\mid q$, no
angular restriction is required.
\end{remark}

%============================================================
% DECLARATIONS
%============================================================
\bigskip
\section*{Declarations}
%=====================
\noindent{\bf{Funding}}\\
This work has been supported by the Ministry of Science, Technological Development and Innovation of the Republic of Serbia [Grant Number: 451-03-34/2026-03/200102].

%=====================
\vspace{0.5cm}

%=====================
\noindent{\bf{Availability of data and materials}}\\
\noindent No data were used to support this study.
%=====================
\vspace{0.5cm}\\
%=====================
\noindent{\bf{Competing interests}}\\
\noindent The author declares that he has no competing interests.
%=====================
\vspace{0.5cm}\\
%=====================
\noindent{\bf{Declaration of generative AI and AI-assisted technologies in the manuscript preparation process}}\\
\noindent During the preparation of this work, the author used Claude (Anthropic) and ChatGPT (OpenAI) to identify relevant references, to verify the mathematical arguments, to assist in the derivation and drafting of parts of the results, and for language editing and improvement of the exposition. The author reviewed, verified and edited all generated content and takes full responsibility for the content of the published article.
%=====================

\end{document}